\documentclass{wscpaperproc}
\usepackage{latexsym}
\usepackage{graphicx}
\usepackage{tikz}
\usepackage{wrapfig}
\usetikzlibrary{arrows.meta,positioning,calc}
\usepackage{mathptmx}
\usepackage[T1]{fontenc}

\usepackage{amsmath}
\usepackage{amsfonts}
\usepackage{amssymb}
\usepackage{amsbsy}
\usepackage{amsthm}
\usepackage{algorithm}
\usepackage{algpseudocode}
\usepackage{graphicx}
\usepackage{array}

\usepackage[pdftex,colorlinks=true,urlcolor=blue,citecolor=black,anchorcolor=black,linkcolor=black]{hyperref}

\newtheoremstyle{wsc}
{3pt}
{3pt}
{}
{}
{\bf}
{}
{.5em}
{}

\theoremstyle{wsc}

\begin{document}

%
%

\pagestyle{fancyplain}

\thispagestyle{plain}
\firstPageHead{}

\chead{\fancyplain{}{\itshape Bosse, Kiabi, Senger, and Gisbrecht}}

\rhead{}
\cfoot{}
\renewcommand{\headrulewidth}{0pt} 

\makeatletter
\let\@internalcite\cite
\def\cite{\def\@citeseppen{-1000}%
    \def\@cite##1##2{(##1\if@tempswa , ##2\fi)}%
    \def\citeauthoryear##1##2##3{##1 ##3}\@internalcite}
\def\citeNP{\def\@citeseppen{-1000}%
    \def\@cite##1##2{##1\if@tempswa , ##2\fi}%
    \def\citeauthoryear##1##2##3{##1 ##3}\@internalcite}
\def\citeN{\def\@citeseppen{-1000}%
    \def\@cite##1##2{##1\if@tempswa, ##2)\else{}\fi}%
    \def\citeauthoryear##1##2##3{##1 (##3)}\@citedata}
\def\citeA{\def\@citeseppen{-1000}%
    \def\@cite##1##2{(##1\if@tempswa , ##2\fi)}%
    \def\citeauthoryear##1##2##3{##1}\@internalcite}
\def\citeANP{\def\@citeseppen{-1000}%
    \def\@cite##1##2{##1\if@tempswa , ##2\fi}%
    \def\citeauthoryear##1##2##3{##1}\@internalcite}
\def\shortcite{\def\@citeseppen{-1000}%
    \def\@cite##1##2{(##1\if@tempswa , ##2\fi)}%
    \def\citeauthoryear##1##2##3{##2 ##3}\@internalcite}
\def\shortciteNP{\def\@citeseppen{-1000}%
    \def\@cite##1##2{##1\if@tempswa , ##2\fi}%
    \def\citeauthoryear##1##2##3{##2 ##3}\@internalcite}
\def\shortciteN{\def\@citeseppen{-1000}%
    \def\@cite##1##2{##1\if@tempswa, ##2\else{}\fi}%
    \def\citeauthoryear##1##2##3{##2 (##3)}\@citedata}
\def\shortciteA{\def\@citeseppen{-1000}%
    \def\@cite##1##2{(##1\if@tempswa , ##2\fi)}%
    \def\citeauthoryear##1##2##3{##2}\@internalcite}
\def\shortciteANP{\def\@citeseppen{-1000}%
    \def\@cite##1##2{##1\if@tempswa , ##2\fi}%
    \def\citeauthoryear##1##2##3{##2}\@internalcite}
\def\citeyear{\def\@citeseppen{-1000}%
    \def\@cite##1##2{(##1\if@tempswa , ##2\fi)}%
    \def\citeauthoryear##1##2##3{##3}\@citedata}
\def\citeyearNP{\def\@citeseppen{-1000}%
    \def\@cite##1##2{##1\if@tempswa , ##2\fi}%
    \def\citeauthoryear##1##2##3{##3}\@citedata}
%
%
%
\def\@citedata{%
    \@ifnextchar [{\@tempswatrue\@citedatax}%
                  {\@tempswafalse\@citedatax[]}%
}

\def\@citedatax[#1]#2{%
\if@filesw\immediate\write\@auxout{\string\citation{#2}}\fi%
  \def\@citea{}\@cite{\@for\@citeb:=#2\do%
    {\@citea\def\@citea{, }\@ifundefined
       {b@\@citeb}{{\bf ?}%
       \@warning{Citation `\@citeb' on page \thepage \space undefined}}%
{\csname b@\@citeb\endcsname}}}{#1}}%

%
\def\@citex[#1]#2{%
\if@filesw\immediate\write\@auxout{\string\citation{#2}}\fi%
  \def\@citea{}\@cite{\@for\@citeb:=#2\do%
    {\@citea\def\@citea{; }\@ifundefined
       {b@\@citeb}{{\bf ?}%
       \@warning{Citation `\@citeb' on page \thepage \space undefined}}%
{\csname b@\@citeb\endcsname}}}{#1}}%

%
\def\@biblabel#1{}
\makeatother



\newdimen\bibindent
\bibindent=0.0em
\def\thebibliography#1{\section*{\refname}\list
   {}{\settowidth\labelwidth{[#1]}
   \leftmargin\parindent
   \itemindent -\parindent
   \listparindent \itemindent
   \itemsep 0pt
   \parsep 0pt}
   \def\newblock{}
   \sloppy
   \sfcode`\.=1000\relax}


\setlength{\baselineskip}{12.7pt}


\title{BEYOND 0.99: PRACTICAL DISCOUNT FACTOR SELECTION IN PRODUCTION CONTROL}


\author{\begin{center}Tobias Bosse\textsuperscript{1,2}, Darius Kiabi\textsuperscript{2}, Christophe Senger\textsuperscript{2}, and Andrej Gisbrecht\textsuperscript{1}\\
        [11pt]
        \textsuperscript{1}ME/MFD2-SO Department, Robert Bosch GmbH, Reutlingen, GERMANY\\
        \textsuperscript{2}Institute for Material Handling and Logistics, Karlsruhe Institute of Technology, Karlsruhe, GERMANY\end{center}
}

\maketitle

\vspace{-10pt}

\begin{center}
\parbox{0.95\textwidth}{\footnotesize
\copyright~2026 IEEE. Personal use of this material is permitted. Permission from IEEE must be obtained for all other uses, in any current or future media, including reprinting or republishing this material for advertising or promotional purposes, creating new collective works, for resale or redistribution to servers or lists, or reuse of any copyrighted component of this work in other works. Accepted for publication in the Proceedings of the 2026 Winter Simulation Conference. The definitive Version of Record will be available through IEEE Xplore.}
\end{center}
\vspace{-6pt}

\section*{ABSTRACT}
In discounted Markov Decision Processes, selecting the discount factor is a practical bottleneck when the objective is steady-state production performance. Exact threshold results show that sufficiently large discount factors yield average- and Blackwell-optimal policies, but these results do not provide an operational selection rule for industrial models with large state spaces. This paper addresses that gap for a reentrant-flow production control problem. We combine policy iteration with a guided search over the discount factor and evaluate each resulting policy by steady-state throughput. We connect this search strategy to Blackwell-optimality theory and show the runtime-accuracy trade-off near a discount factor of one.

\section{INTRODUCTION}
\label{sec:introduction}
Production control problems involving dispatching decisions are natural candidates for Markov decision process (MDP) modeling since they involve sequential control under uncertainty in dynamically evolving systems.
In such settings, steady-state throughput is the most appropriate performance criterion because it reflects sustained long-term average output rather than short-term gains caused by transient effects \cite{puterman1994}.
However, practical solution methods in dynamic programming and reinforcement learning are typically formulated in discounted form and therefore require a discount factor $\gamma \in [0,1)$ as a hyperparameter.

Recent results on the Blackwell discount factor show that every finite MDP admits a threshold above which the discounted problem yields a Blackwell-optimal policy that is also optimal for the steady-state average-reward criterion \cite{grandclement2023reducing}.
However, this result does not identify a computationally convenient discount factor for production control problems.
In practice, conventional choices such as $\gamma=0.99$ may leave steady-state throughput below its attainable level.
Conversely, pushing $\gamma$ close to $1$ makes policy iteration expensive with runtime growing on the order of $\mathcal{O}\!\left(\frac{1}{1-\gamma}\right)$ up to model-size factors \cite{scherrer2016improved}.

We study a reentrant-flow production system in which routing and local control decisions shape future congestion, waiting times, and throughput.
We model the system as a finite MDP and solve discounted variants using policy iteration.
Since the policy space grows combinatorially with the state and action spaces, exhaustive policy evaluation is infeasible, even for moderate instances.
Therefore, we evaluate discounted-optimal policies based on their steady-state throughput and determine which discount factor yields the best steady-state performance at an acceptable computational cost.

This paper makes two contributions. First, we apply Blackwell discount factor theory to an operations research setting, showing empirically that the link between discounted optimization and steady-state performance is exploitable in finite production MDPs.
Second, we propose a practical heuristic for discount-factor selection that balances steady-state performance and computational effort. The heuristic applies to production MDPs whose throughput increases monotonically with the discount factor, a regularity we observe empirically but which does not hold for every finite MDP.

\refsec{sec:literature} reviews the relevant theory and literature on discount-factor selection.
\refsec{sec:model} defines the production MDP, the discounted policy-iteration baseline, and the guided search procedure.
\refsec{sec:results} reports the computational and performance trade-offs observed in the production experiments.
\refsec{sec:conclusion} concludes with limitations and directions for future work.

\section{RELATED WORK}
\label{sec:literature}
This section reviews MDP-based production control and discount-factor selection, and positions our contribution relative to existing approaches.

\subsection{MDPs in Production Control}
MDP formulations for production and scheduling control have a long history. \citeN{gershwin1994manufacturing} establishes the systems-theoretic foundations for decomposition-based production control, treating buffers, machines, and routing as interacting subsystems. \citeN{kumar1994reentrant} demonstrates that reentrant production lines can become unstable under seemingly natural dispatching rules, motivating optimal control formulations.
\shortciteN{monch2011survey} survey MDP and simulation-based scheduling methods for semiconductor manufacturing, identifying discount-factor choice and state-space explosion as recurring practical obstacles.

More recently, reinforcement learning has been applied to production dispatching.
Influential methods such as DQN \shortcite{mnih2015humanlevel}, PPO \shortcite{schulman2017proximal}, and SAC \shortcite{haarnoja2018soft} adopt $\gamma = 0.99$ without structural justification, and production applications follow suit: \citeN{lee2022deep} apply deep Q-learning to semiconductor fab scheduling with a default $\gamma = 0.99$. \citeN{mitterer2025deep} instead tune $\gamma = 0.9687$ for DDQN-based bin relocation in a robotic storage system through \textit{Optuna}-based search \shortcite{akiba2019optuna}, but do not connect this value to structural properties of the MDP. The discount factor is thus treated as a standard hyperparameter rather than a modeling choice derived from the decision problem.

\subsection{Characteristics of Production-Control MDPs}
Production-control MDPs exhibit structural features that distinguish them from generic benchmark problems. Transition matrices are sparse because physical routing constraints limit which states can follow a given state. The reward signal is typically binary and sparse (a delivery occurs or it does not), linking discounted return to throughput. Reentrant flow couples upstream and downstream decisions, so that local improvements may not translate into steady-state gains. The operational objective is inherently steady-state: production systems run continuously, and transient performance is secondary to long-term average output.

\subsection{Discount-Factor Selection}
\citeN{grandclement2023reducing} define a Blackwell discount factor and show that every finite MDP admits a threshold above which solving the discounted problem recovers a Blackwell-optimal policy, and therefore a policy that is also optimal for the average-reward criterion. \citeN{boone2023discounted} derives related threshold bounds for the weaker notion of gain optimality in deterministic policies. Both results build on the classical insight that discounted-optimal policies stabilize for discount factors sufficiently close to one, giving rise to Blackwell optimality \cite{blackwell1962discrete}.

However, these threshold results do not resolve the practical selection problem. The relevant thresholds may lie so close to one that they become computationally unattractive, and they may also be conservative relative to the discount factors at which policies stabilize in practice. \citeN{perotto2018tuning} highlight this tension in deterministic MDPs: larger discount factors more closely recover average-optimal behavior, but iterative methods become more expensive as $\gamma$ approaches one. \citeN{scherrer2016improved} derive policy-iteration complexity bounds with explicit $\mathcal{O}\!\left(\frac{1}{1-\gamma}\right)$ dependence (up to model-size factors), explaining why large discount factors are computationally costly.

The missing element in the current literature is practical guidance that leverages the theoretical links between discounted, average, and Blackwell optimality without requiring exact threshold computation or abandoning the discounted formulation entirely.

\section{PRODUCTION MDP AND SOLUTION APPROACH}
\label{sec:model}

\subsection{Optimality Criteria and Blackwell Threshold}
Finite MDPs admit several relevant optimality criteria. Discounted optimality maximizes expected discounted return for a fixed discount factor $\gamma \in [0,1)$, whereas average optimality targets steady-state mean reward. Blackwell optimality provides the link between the two: a policy is Blackwell-optimal if it is average-optimal and remains discounted-optimal for all discount factors sufficiently close to one \cite{blackwell1962discrete}. In production settings, where the managerial objective is typically steady-state performance, average-reward optimality is the natural benchmark. Discounted formulations nevertheless remain attractive because they are directly compatible with standard dynamic-programming and reinforcement-learning methods.

The practical question is therefore how to choose the discount factor so that the discounted solution also performs well under the steady-state criterion. Smaller discount factors emphasize near-term rewards and usually make the discounted problem easier to solve, but may underrepresent long-term production effects. Discount factors close to one better align the discounted objective with average-reward performance, yet substantially increase computational cost \cite{perotto2018tuning,scherrer2016improved}.

\subsection{Notation and Problem Setup}
We model the production system as a finite MDP and evaluate discounted-optimal policies by their steady-state throughput.
Let $\mathcal{S}$ denote the finite set of states, $\pi$ a stationary deterministic policy that assigns an action to each state, and $\mathbf{T}^\pi$ the corresponding transition probability matrix.
The steady-state distribution $\boldsymbol{\mu}^\pi$ is the row vector satisfying $\boldsymbol{\mu}^\pi = \boldsymbol{\mu}^\pi \mathbf{T}^\pi$ with $\mathbf{1}^T \boldsymbol{\mu}^\pi = 1$. Its entry $\mu^\pi(s)$ gives the long-run fraction of time the system spends in state $s$ under policy $\pi$.
In production MDPs, $\mathbf{T}^\pi$ is typically sparse because physical routing constraints limit feasible state transitions, enabling efficient computation with sparse linear solvers.
The delivery indicator $w(s)$ equals $1$ if a part completes delivery in state~$s$ and $0$ otherwise.
The steady-state throughput is then
\begin{equation}
    \mathrm{TP}(\pi) = \sum_{s \in \mathcal{S}} \mu^\pi(s)\; w(s). \label{eq:throughput}
\end{equation}

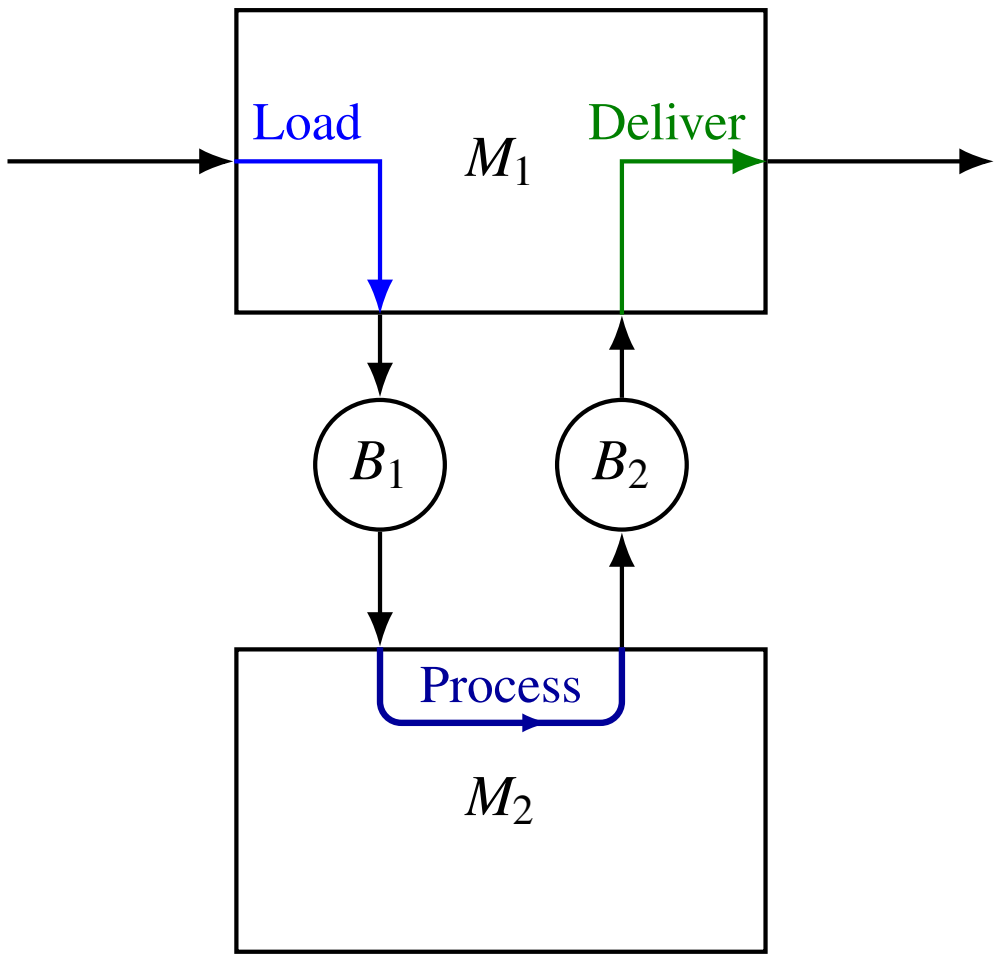
\begin{wrapfigure}{r}{0.48\textwidth}
    \centering
    \begin{tikzpicture}[
            node distance=1.5cm and 1cm,
            box/.style={draw, thick, minimum width=3.5cm, minimum height=2cm, align=center}, 
            buffer/.style={draw, thick, circle, minimum size=0.8cm},
            arrow/.style={-Latex, thick}
        ]
        \node[box] (M1) {$M_1$};
        \node[box, below=2.2cm of M1] (M2) {$M_2$}; 

        \coordinate (M1_out1) at ([xshift=-0.8cm]M1.south);
        \coordinate (M1_in2) at ([xshift=0.8cm]M1.south);
        \coordinate (M2_in1) at ([xshift=-0.8cm]M2.north);
        \coordinate (M2_out2) at ([xshift=0.8cm]M2.north);

        \node[buffer, below=0.55cm of M1_out1] (B1) {$B_1$}; 
        \node[buffer, below=0.55cm of M1_in2] (B2) {$B_2$};  

        \draw[arrow] (M1_out1) -- (B1);
        \draw[arrow] (B1) -- (M2_in1);
        \draw[arrow] (M2_out2) -- (B2);
        \draw[arrow] (B2) -- (M1_in2);

        \draw[arrow] ([xshift=-1.5cm]M1.west) -- (M1.west);
        \draw[arrow] (M1.east) -- ([xshift=1.5cm]M1.east);

        \draw[arrow, blue] (M1.west) -- (M1.west -| M1_out1) node[above, font=\small, midway, blue] {Load} |- ([yshift=0.2cm]M1_out1) -- ++(0,-0.2cm);
        \draw[arrow, green!50!black] (M1_in2) |- (M1.east) node[above, font=\small, pos=0.55, xshift=0.2cm, green!50!black] {Deliver};

        \coordinate (p_start) at (M2_in1);
        \coordinate (p_end) at (M2_out2);
        \draw[blue!60!black, very thick, rounded corners] (p_start) -- ++(0,-0.5) -| (p_end);
        \draw[blue!60!black, -Latex, thin] ($(p_end |- p_start)+(-0.5,-0.5)$) -- ++(0.01,0);
        \node[font=\small,blue!60!black] at ([yshift=-0.25cm]M2.north) {Process};
    \end{tikzpicture}
    \caption{Reentrant-flow production system with machines $M_1$, $M_2$ and buffers $B_1$, $B_2$.}
    \label{fig:reentrant_system}
\end{wrapfigure}

\subsection{Production Control as an MDP}
We consider a two-machine reentrant production system (see Figure \ref{fig:reentrant_system}) with machines $M_1$ and $M_2$, finite buffers $B_1$ and $B_2$, and routing
\[
    M_1 \rightarrow M_2 \rightarrow M_1.
\]
Time is discrete. Buffers decouple adjacent machines: an empty buffer starves the downstream process, and a full buffer blocks the upstream process.
The three processing steps have deterministic durations $1$, $2$, and $1$. Both machines evolve independently according to geometric failure and repair processes. Upstream supply and the downstream sink are assumed unlimited. At $M_1$, the controller chooses between \emph{Load} and \emph{Deliver} whenever both actions are feasible; $M_2$ processes automatically whenever a part is present.

We formulate the system as a finite MDP with state space $(b_1,b_2,\alpha_1,\alpha_2,ip)$ where $b_k\in\{0,\dots,N\}$ denotes the occupancy of buffer $B_k$, $\alpha_i\in\{0,1\}$ indicates whether machine $M_i$ is up or down, and $ip\in\{0,1\}$ tracks the intermediate processing phase of $M_2$ as its service spans two time steps. State transitions combine deterministic processing logic with stochastic failures and repairs. We set the mean time to failure $\mathrm{MTTF}$ to 100 steps and mean time to repair $\mathrm{MTTR}$ to 10 steps, corresponding to per-step failure and repair probabilities $p=0.01$ and $r=0.1$ for both machines.
The reward is $1$ for each completed delivery and $0$ otherwise. Hence, the long-term average reward equals steady-state throughput.

Because the number of stationary deterministic policies in a finite MDP with state space $\mathcal{S}$ and per-state action set $\mathcal{A}$ is $|\mathcal{A}|^{|\mathcal{S}|}$, the policy space grows exponentially with the number of states. In our model, the state is given by $(b_1,b_2,\alpha_1,\alpha_2,ip)$, where the buffer occupancies depend on the capacity $N$. For buffer size $N=12$, this yields $|\mathcal{S}|=1252$ feasible states.
Since most decision states offer two actions, the number of candidate policies is on the order of $2^{1252}\approx 5\times 10^{376}$. Exhaustive enumeration is therefore infeasible even for moderate instances, which motivates the use of policy iteration.


\subsection{Discounted Policy Iteration Baseline}
Our baseline is a full sweep over a predefined grid of discount factors. For each grid point, we record the discounted-optimal policy $\pi_\gamma$, its steady-state throughput $\mathrm{TP}(\pi_\gamma)$, and the runtime.

For a discount factor $\gamma\in[0,1)$, let $\pi_\gamma$ denote a discounted-optimal policy obtained by policy iteration. The discounted value function $v_\gamma^{\pi}(s)$ gives the expected discounted return starting from state $s$ under policy $\pi$.
For each $\gamma$, we compute $\pi_\gamma$ by policy iteration and then evaluate $\mathrm{TP}(\pi_\gamma)$ via steady-state analysis. This separates the computational objective used for optimization (discounted return) from the operational criterion used for performance assessment (steady-state throughput).

\subsection{Guided Discount-Factor Selection}
As $\gamma$ approaches $1$, performance gains diminish while policy-iteration cost grows inversely with $1-\gamma$.
This trade-off motivates a guided search that identifies a good discount factor without sweeping the entire grid.
Our approach combines warm-started policy iteration with a knee-detection stopping rule and uses Blackwell-threshold estimation by bisection as a validation tool. A warm start initializes policy iteration at a given discount factor with the optimal policy computed for the previous, smaller discount factor.

\subsubsection{Warm-Started Sweep with Knee Detection}
The heuristic sweeps from $\gamma=0.99$ toward $1$ on a predefined grid.
At each new grid point, the algorithm initializes the value function from the preceding $\gamma$ and performs one policy-evaluation and one greedy-improvement step. This single-step combination detects flat regions between policy changes at low computational cost.
If the policy changes, we run a warm-started policy iteration, evaluate $\mathrm{TP}(\pi_\gamma)$, and update the knee statistic. Otherwise, the grid point is skipped.

The knee of the throughput-versus-$\gamma$ curve is the point of strongest curvature, where the marginal throughput gain per unit increase in $\gamma$ drops most sharply. We identify this knee as the grid point with the most negative second derivative of $\mathrm{TP}(\pi_\gamma)$ with respect to $\gamma$. The algorithm stops once a fixed number $P$ of subsequent grid points show less negative second derivatives (patience criterion). It returns the best policy found up to the stopping point. In our experiments, the returned policy was always the last one computed, since throughput increased monotonically with $\gamma$.

This stopping rule is heuristic. It provides no worst-case guarantee on the optimality gap, and its reliability depends on the diminishing-returns structure of the throughput curve. We treat monotonicity of $\gamma \mapsto \mathrm{TP}(\pi_\gamma)$ as an empirical property of the production models studied here. \refsec{sec:results} reports the empirical performance and discusses sensitivity to the patience parameter.

\subsubsection{Blackwell Discount Factor Estimation by Bisection}
To validate the knee heuristic and quantify how far it operates below the true Blackwell threshold, we estimate a Blackwell discount factor by binary search for each model instance. The search interval is $[0.99,1)$.

For any tested discount factor $\gamma$, the routine computes a discounted-optimal policy $\pi_\gamma$ (initialized by a warm start from the previous solution), evaluates $\mathrm{TP}(\pi_\gamma)$, and forms the throughput gap
$
    \Delta_{\mathrm{TP}}(\gamma)=\mathrm{TP}(\pi^{\mathrm{*}})-\mathrm{TP}(\pi_\gamma),
$
where $\pi^*$ denotes the steady-state-throughput-optimal policy.
A discount factor is classified as being on the Blackwell side if $\Delta_{\mathrm{TP}}(\gamma)=0$, i.e., the discounted-optimal policy achieves optimal steady-state throughput.
The binary search starts from $\text{left}=0.99$ and $\text{right}=\gamma_{\max}<1$ (the largest representable value below $1$). Each iteration evaluates the midpoint $\gamma_M=(\text{left}+\text{right})/2$:
\begin{itemize}
    \item if $\gamma_M$ is on the Blackwell side, set $\text{right}\leftarrow\gamma_M$;
    \item else set $\text{left}\leftarrow\gamma_M$.
\end{itemize}
The search terminates when $\text{right}-\text{left}\le10^{-12}$. The estimate $\gamma_{\mathrm{BW}}^*$ is the final right endpoint: the smallest tested discount factor that still satisfies the Blackwell criterion.

\section{RESULTS AND DISCUSSION}
\label{sec:results}

First, we examine optimality convergence for a single MDP configuration with buffer size 12, corresponding to a state cardinality of 1252.
Next, we analyze computational cost and quantify the benefit of warm starts.
We then present the main benchmark across model sizes, including the empirically identified Blackwell discount factors, the knee discount factors from guided search, and the discount factors that attain selected optimality-gap targets.
Finally, we discuss quantified improvements, sensitivity of the knee heuristic, and limitations of these findings.
All experiments ran on one machine (16-core Intel Core Ultra 7 165H, 32 GB RAM) with Python 3.13, NumPy, and SciPy.

\subsection{Throughput Trends and Policy Transitions}
\begin{figure}[htbp]
    \centering
    \begin{tikzpicture}
        \begin{scope}
            \clip (0,0) rectangle (0.92\columnwidth,0.47\columnwidth);

            \node[inner sep=0, outer sep=0, anchor=south west] (mainfig) at (0,0)
            {\includegraphics[width=0.92\columnwidth]{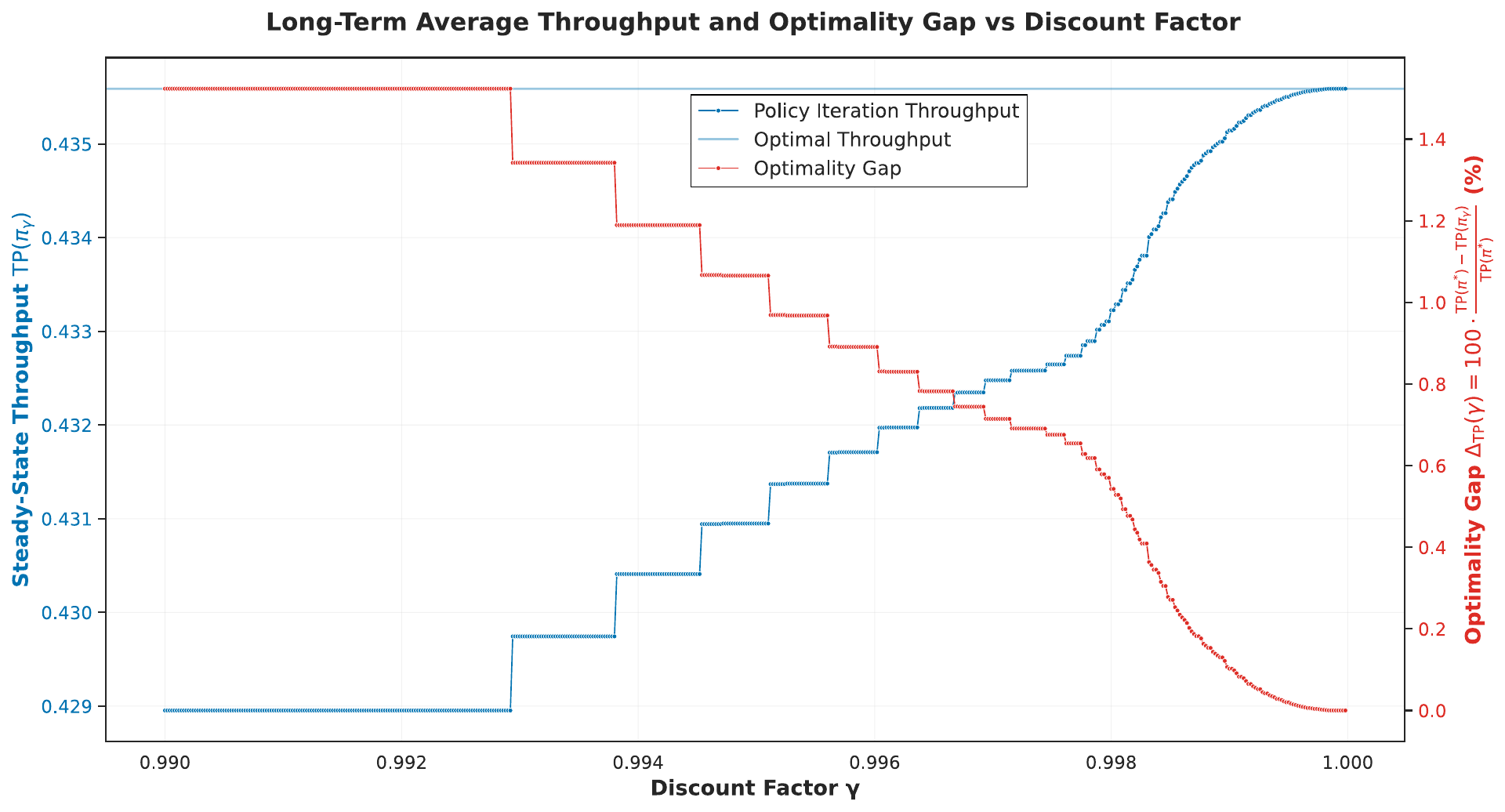}};
        \end{scope}

        \begin{scope}[
                shift={(mainfig.south west)},
                x={($(mainfig.south east) - (mainfig.south west)$)},
                y={($(mainfig.north west) - (mainfig.south west)$)}
            ]
            \coordinate (zoomtarget) at (0.81,0.215);
            \draw[draw=black, very thick] (0.81,0.115) rectangle (0.91,0.215);
            \node[anchor=south, font=\footnotesize] at (0.86,0.215)
            {see Figure~\ref{fig:throughput_gamma_gap_zoom}};
        \end{scope}
    \end{tikzpicture}
    \caption{Steady-state throughput and optimality gap as a function of the discount factor.}
    \label{fig:throughput_gamma}
\end{figure}
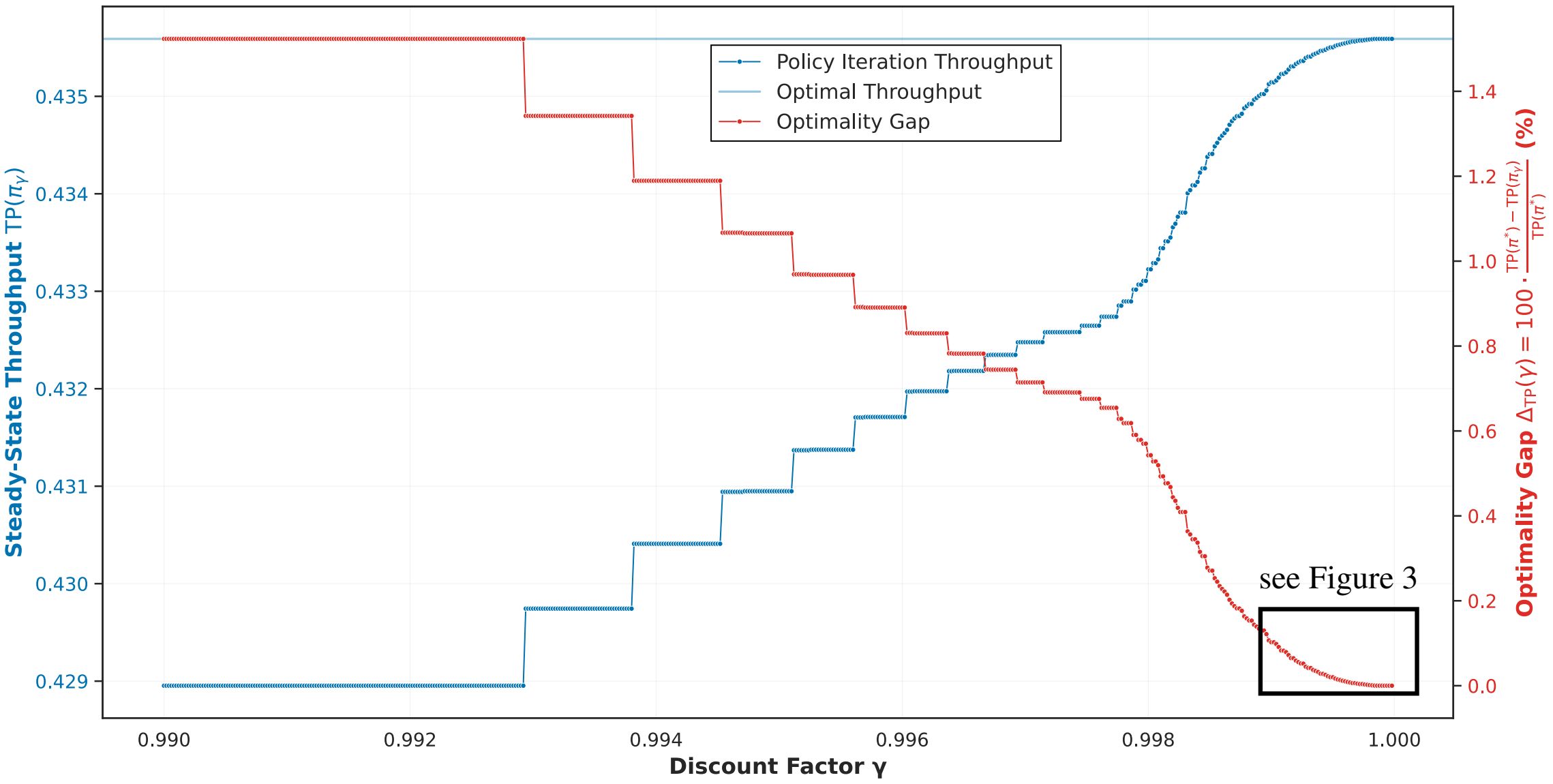

\begin{figure}[htbp]
    \centering
    \begin{tikzpicture}
        \begin{scope}
            \clip (0,0) rectangle (0.92\columnwidth,0.46\columnwidth);
            \node[inner sep=0, outer sep=0, anchor=south west] (zoomfig) at (0,0)
            {\includegraphics[width=0.92\columnwidth]{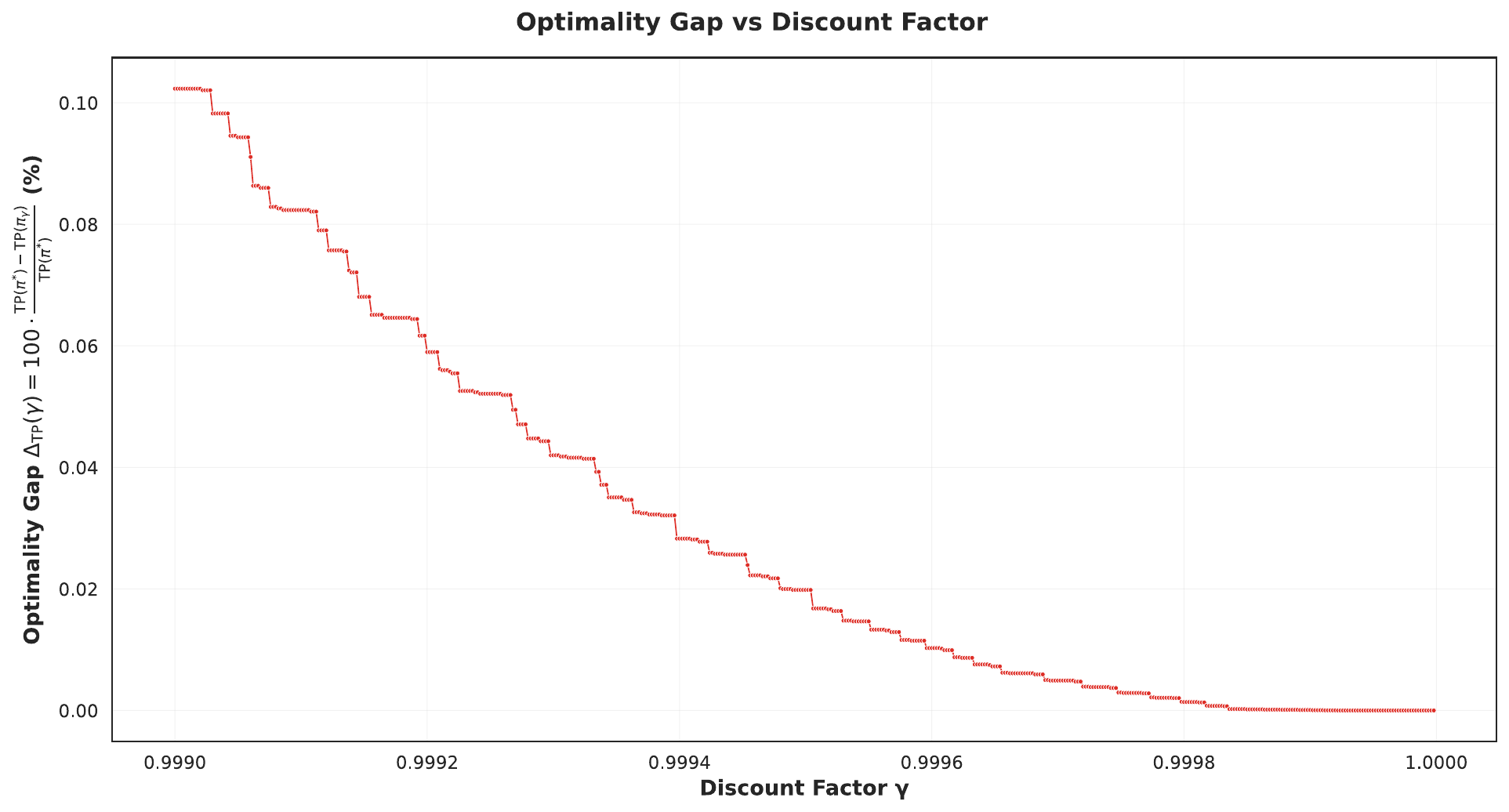}};
        \end{scope}

        \begin{scope}[
                shift={(zoomfig.south west)},
                x={($(zoomfig.south east) - (zoomfig.south west)$)},
                y={($(zoomfig.north west) - (zoomfig.south west)$)}
            ]
            \draw[draw=black, very thick] (0.73,0.1) rectangle (0.93,0.2);

            \begin{scope}
                \clip (0.58,0.28) rectangle (0.96,0.55);
                \node[inner sep=0, outer sep=0, anchor=south west] at ({0.58 - 1.9*0.73},{0.28 - 1.9*0.1})
                {\includegraphics[width=1.748\columnwidth]{figures_mini_reentrant_simplified_throughput_vs_discount_gap_zoom_svg-tex.pdf}};
            \end{scope}
            \draw[draw=black, very thick] (0.58,0.28) rectangle (0.96,0.55);
        \end{scope}
    \end{tikzpicture}
    \caption{Zoomed-in view of the optimality gap in the $\gamma \in [0.999, 1)$ region.}
    \label{fig:throughput_gamma_gap_zoom}
\end{figure}

Figure~\ref{fig:throughput_gamma} shows the main throughput curve $\mathrm{TP}(\pi_{\gamma})$ (blue).
Throughput behaves monotonically: larger discount factors yield the same or higher $\mathrm{TP}(\pi_{\gamma})$.
The curve shows larger steps at lower discount factors, followed by sections with little or no improvement, then a gradual approach to the best observed value.
We call a change in the discounted-optimal policy between adjacent grid points a \emph{policy transition point}. These transition points indicate where the solution changes as $\gamma$ approaches $1$.
Although this pattern does not hold at every individual transition point, Figure~\ref{fig:throughput_gamma} suggests that larger improvements tend to occur at lower discount factors, whereas gains at higher discount factors are usually smaller.
Figure~\ref{fig:throughput_gamma_gap_zoom} highlights the Blackwell-optimal region near $\gamma=1$, where further increases do not improve steady-state throughput.
Figures for other tested MDP configurations show the same qualitative pattern.

\subsection{Computational Cost}
\begin{figure}[htbp]
    \centering
    \begin{tikzpicture}
        \begin{scope}
            \clip (0,0) rectangle (0.92\columnwidth,0.46\columnwidth);
            \node[inner sep=0, outer sep=0, anchor=south west] at (0,0)
            {\includegraphics[width=0.92\columnwidth]{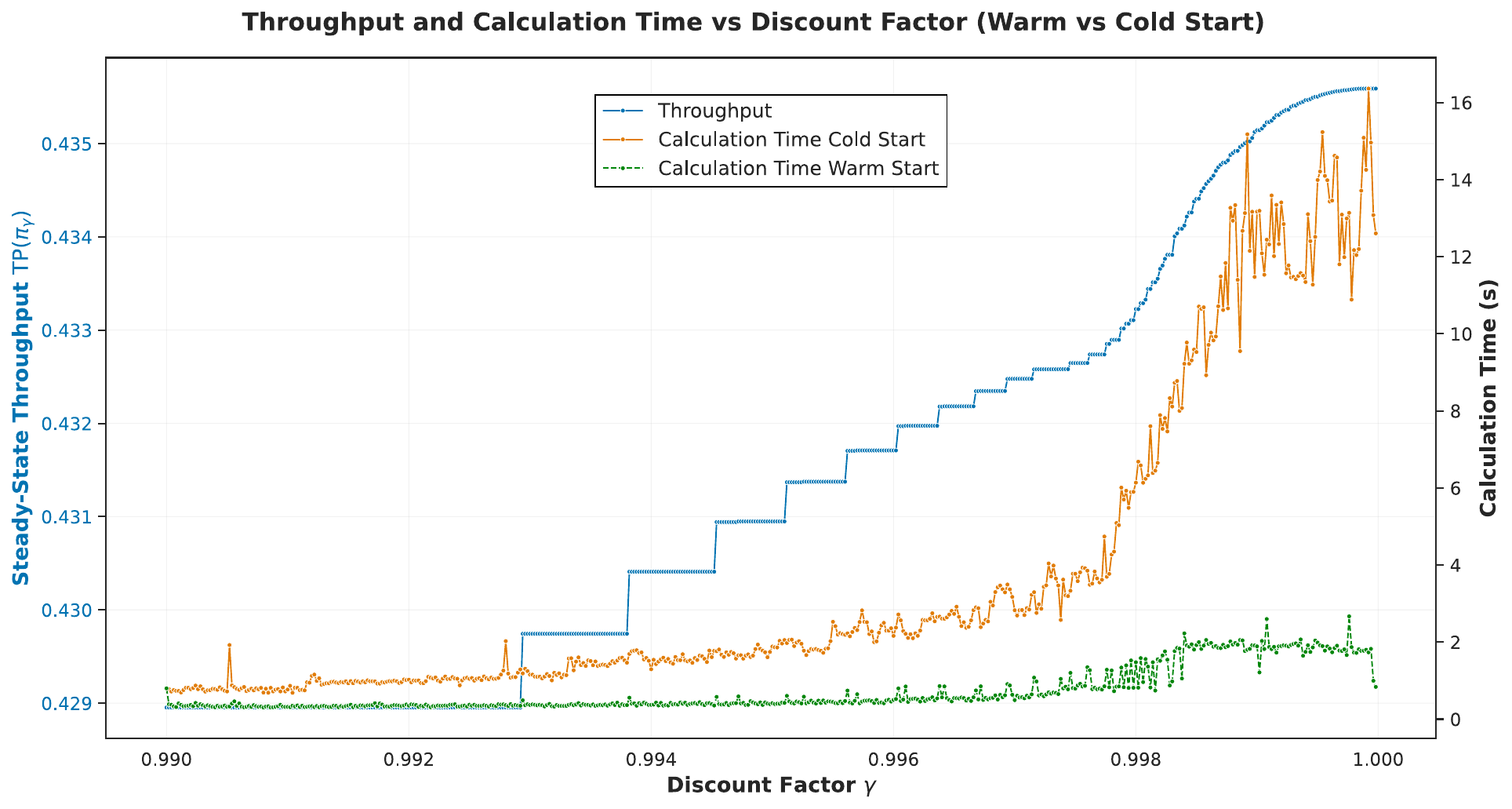}};
        \end{scope}
    \end{tikzpicture}
    \caption{Single policy iteration runtime across the discount-factor grid under cold start and warm start between adjacent discount factors.}
    \label{fig:runtime_warm_vs_cold}
\end{figure}

Figure~\ref{fig:runtime_warm_vs_cold} compares single policy iteration runtime across the discount-factor grid under cold start and warm start between adjacent discount factors.
Table~\ref{tab:knee_vs_blackwell} summarizes the main benchmark: best throughput, throughput from guided search, and its corresponding runtime.

The cold start curve in Figure~\ref{fig:runtime_warm_vs_cold} is consistent with \cite{scherrer2016improved}: policy-iteration effort grows on the order of $\mathcal{O}\!\left(\frac{1}{1-\gamma}\right)$ (up to model-size factors) as $\gamma \to 1$. This trend explains why very large discount factors become computationally expensive even when throughput gains are small.

Warm starts change this runtime profile. We initialize each policy iteration at grid point $\gamma_{k+1}$ with the policy found at $\gamma_k$.
The first policy iteration has the same cost as a cold start, but subsequent policy iterations are much cheaper while the discounted-optimal policy remains unchanged.
Runtime spikes in the warm start curve in Figure~\ref{fig:runtime_warm_vs_cold} coincide with throughput jumps and mark policy transitions. Between these transitions, warm starts keep additional policy iterations cheap, likely because adjacent discount factors induce similar policies. Near the final plateau, runtime drops again because the policy from the previous warm start is already Blackwell-optimal for the remaining discount factors.

\subsection{Blackwell Factors and Knee Values}
\begin{figure}[htbp]
    \centering
    \begin{tikzpicture}
        \begin{scope}
            \clip (0,0) rectangle (0.92\columnwidth,0.47\columnwidth);

            \node[inner sep=0, outer sep=0, anchor=south west] at (0,0)
            {\includegraphics[width=0.92\columnwidth]{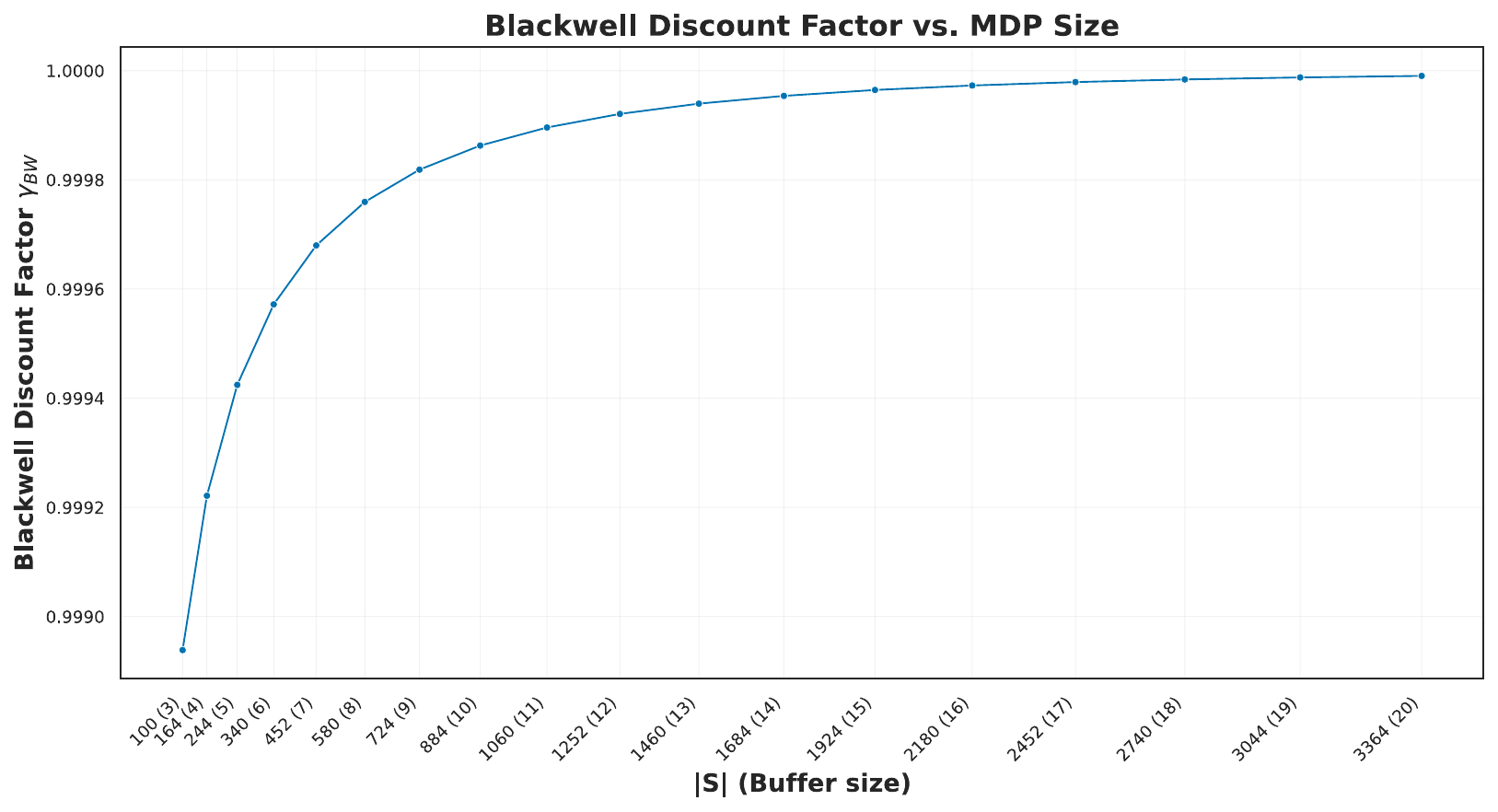}};
        \end{scope}
    \end{tikzpicture}
    \caption{MDP size versus experimentally found Blackwell discount factor.}
    \label{fig:buffer_upper_bound}
\end{figure}

Figure~\ref{fig:buffer_upper_bound} gives an overview of the corresponding Blackwell discount factors and shows that the experimentally identified upper bound increases monotonically and approaches $1$ with increasing MDP size.

Table~\ref{tab:blackwell_factors} reports the experimentally found Blackwell discount factors alongside the guided-search knee discount factors across different state cardinalities and buffer sizes. Here, $|\mathcal{S}|$ denotes the state cardinality, $N$ the buffer size, Emp.\ $\gamma_{\mathrm{BW}}^*$ the empirical upper bound on the Blackwell discount factor (the corresponding lower bound lies $10^{-12}$ below, which equals the bisection tolerance), and Theoretical~UB the formal upper bound from \cite{grandclement2023reducing}. The quantity $\gamma_{\mathrm{Knee}}$ is the knee discount factor selected by the guided-search procedure. The values $\mathrm{TP}(\pi_{\gamma_{\mathrm{Knee}}})$ and $\mathrm{TP}(\pi_{\gamma_{\mathrm{BW}}})$ denote the steady-state throughput under the knee policy and the Blackwell-optimal policy, respectively. The Knee column reports the total runtime of the guided-search heuristic. As a reference baseline, the Oracle column reports the runtime of a single policy iteration executed directly at the empirical $\gamma_{\mathrm{BW}}^*$. This oracle scenario assumes that $\gamma_{\mathrm{BW}}^*$ is known a priori and therefore represents an idealized lower bound on the time needed to obtain a Blackwell-optimal policy.

Both the empirical and the theoretical Blackwell discount factors increase with MDP size. The theoretical upper bound is far more conservative than the experimentally identified Blackwell threshold and is not practically usable in this setting. Furthermore, the guided-search knee discount factors are substantially smaller, lying between $0.996200$ and $0.998486$, yet they still yield throughput values very close to the Blackwell-optimal benchmark.
The relative throughput gap ranges from $0.01\%$ to $1.02\%$.
Hence, near-steady-state performance can be achieved well before the Blackwell region is reached for these MDP instances.
For larger MDPs, the knee heuristic becomes substantially faster, even though the comparison favors the oracle, whose runtime covers only a single policy iteration at the known $\gamma_{\mathrm{BW}}^*$.

\begin{figure}[htbp]
    \centering
    \begin{tikzpicture}
        \begin{scope}
            \clip (0,0) rectangle (0.92\columnwidth,0.52\columnwidth);

            \node[inner sep=0, outer sep=0, anchor=south west] at (0,0)
            {\includegraphics[width=0.92\columnwidth]{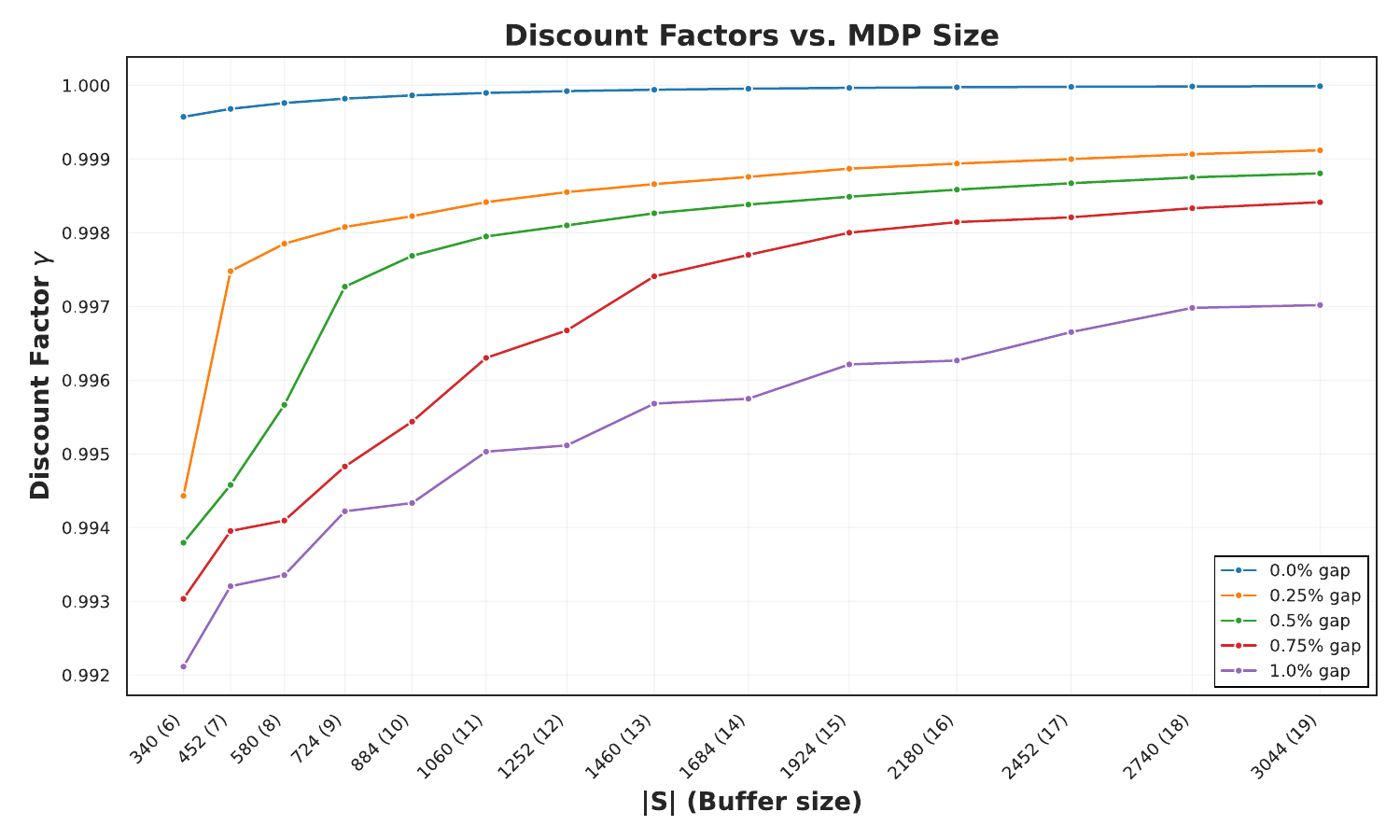}};
        \end{scope}
    \end{tikzpicture}
    \caption{MDP size versus experimentally found Blackwell discount factor and optimality gaps.}
    \label{fig:buffer_upper_bound_combined}
\end{figure}

Figure \ref{fig:buffer_upper_bound_combined} reports the empirically found first discount factors that reach the optimality gap targets of 1\%, 0.75\%, 0.5\%, and 0.25\%.

\begin{table}[htbp]
    \caption{Blackwell discount factors and guided-search knee discount factors by MDP size.}
    \label{tab:blackwell_factors}%
    \label{tab:knee_vs_blackwell}
    \centering
    \renewcommand{\arraystretch}{1.0}
    \setlength{\tabcolsep}{4pt}
    \footnotesize
    \begin{tabular}{rr c c rrrr r}
        \hline
        $|\mathcal{S}|$ & $N$ & Emp.\ $\gamma_{\mathrm{BW}}^*$ & Theoretical UB                                      & $\gamma_{\mathrm{Knee}}$ & $\mathrm{TP}(\pi_{\gamma_{\mathrm{Knee}}})$ & $\mathrm{TP}(\pi_{\gamma_{\mathrm{BW}}})$ & \multicolumn{2}{c}{Runtime [s]}          \\
                        &     &                                & {\footnotesize\shortcite{grandclement2023reducing}} &                          &                                             &                                           & Knee                            & Oracle \\
        \hline
        164             & 4   & 0.999221266134                 & $\approx 1\!-\!10^{-140782}$                        & 0.998343                 & 0.421411                                    & 0.421456                                  & 0.5                             & 0.7    \\
        244             & 5   & 0.999424376799                 & $\approx 1\!-\!10^{-311166}$                        & 0.998486                 & 0.424178                                    & 0.424277                                  & 0.8                             & 0.8    \\
        340             & 6   & 0.999571838996                 & $\approx 1\!-\!10^{-603602}$                        & 0.997914                 & 0.426296                                    & 0.426655                                  & 1.2                             & 0.9    \\
        452             & 7   & 0.999679839017                 & $\approx 1\!-\!10^{-1066056}$                       & 0.997857                 & 0.428063                                    & 0.428686                                  & 1.1                             & 1.4    \\
        580             & 8   & 0.999759515698                 & $\approx 1\!-\!10^{-1754490}$                       & 0.997943                 & 0.429612                                    & 0.430441                                  & 1.6                             & 1.9    \\
        724             & 9   & 0.999818658909                 & $\approx 1\!-\!10^{-2732857}$                       & 0.996200                 & 0.429801                                    & 0.431974                                  & 2.4                             & 3.2    \\
        884             & 10  & 0.999862790529                 & $\approx 1\!-\!10^{-4073104}$                       & 0.996286                 & 0.430651                                    & 0.433323                                  & 1.6                             & 5.4    \\
        1060            & 11  & 0.999895869442                 & $\approx 1\!-\!10^{-5855170}$                       & 0.996371                 & 0.431443                                    & 0.434520                                  & 3.9                             & 8.6    \\
        1252            & 12  & 0.999920761233                 & $\approx 1\!-\!10^{-8166988}$                       & 0.996943                 & 0.432476                                    & 0.435589                                  & 7.8                             & 15.0   \\
        1460            & 13  & 0.999939556989                 & $\approx 1\!-\!10^{-11104483}$                      & 0.996486                 & 0.432876                                    & 0.436550                                  & 7.7                             & 25.7   \\
        1684            & 14  & 0.999953793223                 & $\approx 1\!-\!10^{-14771575}$                      & 0.996543                 & 0.433526                                    & 0.437418                                  & 11.9                            & 38.5   \\
        1924            & 15  & 0.999964605666                 & $\approx 1\!-\!10^{-19280175}$                      & 0.996600                 & 0.434138                                    & 0.438207                                  & 18.7                            & 63.5   \\
        2180            & 16  & 0.999972838160                 & $\approx 1\!-\!10^{-24750191}$                      & 0.996657                 & 0.434714                                    & 0.438926                                  & 26.9                            & 96.5   \\
        2452            & 17  & 0.999979120471                 & $\approx 1\!-\!10^{-31309520}$                      & 0.996714                 & 0.435258                                    & 0.439584                                  & 37.4                            & 155.7  \\
        2740            & 18  & 0.999983924500                 & $\approx 1\!-\!10^{-39094056}$                      & 0.996743                 & 0.435773                                    & 0.440189                                  & 45.4                            & 231.5  \\
        3044            & 19  & 0.999987605121                 & $\approx 1\!-\!10^{-48247683}$                      & 0.996771                 & 0.436260                                    & 0.440747                                  & 58.3                            & 302.8  \\
        \hline
    \end{tabular}
\end{table}



The separation-based bound from \cite{grandclement2023reducing} yields $\gamma_{\mathrm{BW}}\le 1-\eta(M)$, with
\begin{equation*}
    \eta(M)=\frac{1}{2N^{N/2+2}(L+1)^{N}},\qquad N=2|\mathcal{S}|-1,
\end{equation*}
where $L$ is a polynomial-coefficient sum bound that depends on model parameters.
Because $N^{N/2+2}$ grows hyper-exponentially, $\eta(M)$ falls far below IEEE-754 double-precision limits ($\varepsilon\approx 2.22\times 10^{-16}$, smallest normal $\approx 2.22\times 10^{-308}$), so the computed bound $1-\eta(M)=1.0$ exactly.
Table~\ref{tab:blackwell_factors} reports the theoretical upper bound in the form $1-\eta(M)$ alongside the empirical Blackwell factors to illustrate this gap: even for the smallest instance ($|\mathcal{S}|=164$), $\eta(M)\approx 10^{-140782}$.

\subsection{Discussion and Limitations}

\subsubsection{Quantified Improvement}
The knee heuristic provides substantial computational savings with minimal throughput loss. Across all tested MDP sizes, the relative throughput gap between the knee policy and the Blackwell-optimal policy ranges from $0.01\%$ to $1.02\%$. For the largest instance ($|\mathcal{S}|=3044$), the knee heuristic requires 58.3\,s compared to 302.8\,s for a single cold-start policy iteration at $\gamma_{\mathrm{BW}}^*$, a $5.2\times$ speedup, while sacrificing only $1.02\%$ throughput.

These results also demonstrate that the common default $\gamma=0.99$ is insufficient for production-control MDPs of this type. For all tested instances, both the empirical Blackwell factors and the knee factors exceed $0.99$, confirming that the default value operates below the region where meaningful policy improvements occur for production-throughput objectives. For the buffer-size-12 instance, $\gamma=0.99$ yields a steady-state throughput loss of 1.52\% relative to the Blackwell-optimal policy.

Compared to alternative approaches, the Blackwell-optimality framework provides a principled performance benchmark that pure hyperparameter tuning (for example, \textit{Optuna}-based search) lacks: above the Blackwell threshold, no further discount-factor increase can improve steady-state performance. Average-reward methods avoid the selection problem entirely but sacrifice the computational convenience of the discounted formulation, and they do not guarantee Blackwell-optimal policies: when several average-optimal policies exist, average-reward criteria cannot distinguish among them, whereas Blackwell optimality selects the one that also optimizes the discounted value as $\gamma \to 1$. The knee heuristic occupies a middle ground, exploiting the discounted formulation while identifying where larger discount factors yield diminishing returns.

\subsubsection{Sensitivity of the Knee Heuristic}
The knee-detection mechanism depends on three parameters: grid resolution, the patience parameter $P$, and the flat-reset threshold $F$. Finer grids resolve policy transitions more precisely but raise cost and can shift the detected knee when additional transition points become visible. Larger $P$ tolerates more consecutive non-improving grid points before stopping, capturing late knees at additional cost. The threshold $F$ resets the candidate knee after extended flat regions, preventing the search from locking onto early transient fluctuations.

In our experiments, the knee location remained stable across reasonable parameter variations (grid sizes from 200 to 500 points in $[0.99, 1)$, patience $P \in \{3,5,7\}$), consistently falling in $\gamma \in [0.996, 0.999]$ across all MDP sizes, because throughput improvements concentrated in a single transition region. Ambiguous cases with several regions of strong curvature would require a finer grid or domain knowledge. The stopping criterion provides no worst-case guarantee on the optimality gap. Its reliability depends on the diminishing-returns structure that we observed consistently here but that the counterexample below shows can fail in general MDPs.

\subsubsection{Structural Guarantees and Practical Implications}
The threshold results in \cite{grandclement2023reducing,boone2023discounted} remain important as structural guarantees, but they are conservative as operational tuning rules for the tested instances. In our data, the final observed policy-transition point provides practical lower-bound evidence for where throughput has effectively stabilized, whereas the theoretical Blackwell bound remains a safe upper bound. For practitioners, the implication is direct: selecting a discount factor that meets a predefined performance target (for example, a 1\% throughput gap) is often the better decision than pursuing an exact optimum at much higher runtime.
This interpretation relies on the observed monotone throughput pattern. We therefore examine monotonicity explicitly next and delineate where this pattern can fail.

Across all tested instances, steady-state throughput improved monotonically with increasing discount factor $\gamma$ and reached a plateau where further increases produced negligible throughput improvements. Policy transition points (i.e., discount factors at which the discounted-optimal policy changes), which aligned with inflection points in the throughput curve, mark meaningful shifts in policy structure. No local non-monotone regions appeared in our experiments. We treat this monotonic pattern as an empirical regularity of the production model rather than a general property of finite MDPs. The following counterexample shows that monotonicity can fail.

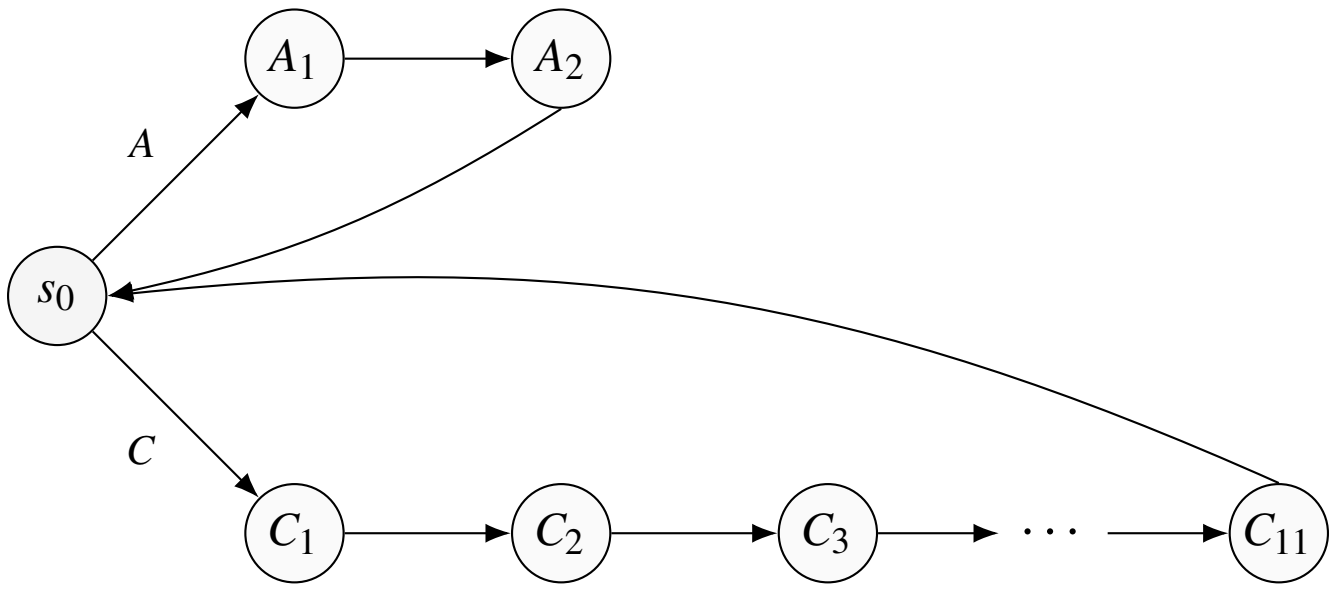
\begin{figure}[htbp]
    \centering
    \begin{tikzpicture}[
            >=Latex,
            node distance=11mm and 11mm,
            state/.style={circle,draw,minimum size=6.5mm,inner sep=0pt,font=\footnotesize},
            choice/.style={state,fill=black!4},
            forced/.style={state,fill=black!2}
        ]
        \node[choice] (s0) {$s_0$};
        \node[forced, above right=of s0] (a1) {$A_1$};
        \node[forced, right=of a1] (a2) {$A_2$};
        \node[forced, below right=of s0] (c1) {$C_1$};
        \node[forced, right=of c1] (c2) {$C_2$};
        \node[forced, right=of c2] (c3) {$C_3$};
        \node (cdots) [right=8mm of c3] {$\cdots$};
        \node[forced, right=8mm of cdots] (c11) {$C_{11}$};

        \draw[->] (s0) -- node[above left, font=\scriptsize] {$A$} (a1);
        \draw[->] (s0) -- node[below left, font=\scriptsize] {$C$} (c1);
        \draw[->] (a1) -- (a2);
        \draw[->] (a2.south) to[bend left=10] node[font=\scriptsize, below] {} (s0.east);
        \draw[->] (c1) -- (c2);
        \draw[->] (c2) -- (c3);
        \draw[->] (c3) -- (cdots);
        \draw[->] (cdots) -- (c11);
        \draw[->] (c11.north) to[bend right=15] node[font=\scriptsize, below] {} (s0.east);
    \end{tikzpicture}
    \caption{Deterministic MDP counterexample. State $s_0$ selects the short $A$-cycle (period~3) or the longer $C$-cycle (period~12).}
    \label{fig:counterexample_mdp}
\end{figure}

Consider the fully deterministic communicating MDP in Figure~\ref{fig:counterexample_mdp}. Only state~$s_0$ offers a decision between two actions. All other states have a single forced action. Therefore this MDP has exactly two deterministic policies, one choosing $A$ at~$s_0$ and one choosing $C$ at~$s_0$. Action~$A$ induces a short cycle $s_0\!\to\!A_1\!\to\!A_2\!\to\!s_0$ (period~3) with per-step deliveries $(1,\,0.8,\,0)$. Action~$C$ induces a longer cycle $s_0\!\to\!C_1\!\to\!\cdots\!\to\!C_{11}\!\to\!s_0$ (period~12) with deliveries $(0.8,\,1,\,1,\,1,\,1,\,0,\,0,\,0,\,0,\,0,\,0,\,0)$.

The two stationary policies $\pi^A$ (always~$A$) and $\pi^C$ (always~$C$) yield steady-state throughput
$\mathrm{TP}(\pi^A)=(0+1+0.8)/3=0.6$ and $\mathrm{TP}(\pi^C)=(0.8+4)/12=0.4$,
so $\pi^A$ is steady-state-throughput-optimal. Because both trajectories are periodic, the discounted values at~$s_0$ admit closed forms derived from the Bellman equation \cite{bellman1957dynamic}:
\[
    V_\gamma^{\pi^A}(s_0)=\frac{1+0.8\gamma}{1-\gamma^3},\qquad
    V_\gamma^{\pi^C}(s_0)=\frac{0.8+\gamma+\gamma^2+\gamma^3+\gamma^4}{1-\gamma^{12}}.
\]

\begin{figure}[htbp]
    \centering
    \includegraphics[width=0.6\columnwidth]{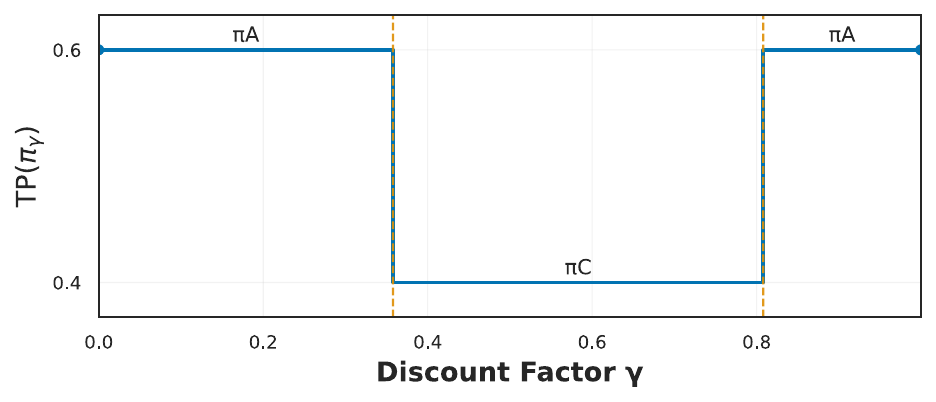}
    \caption{Steady-state throughput versus discount factor for the counterexample MDP.}
    \label{fig:discounted_policy_throughput_counterexample}
\end{figure}

The key mechanism is that discounting penalizes late deliveries. For small~$\gamma$ (e.g.\ $0.1$), the shorter $A$-cycle dominates because it returns rewards sooner. For intermediate~$\gamma$ (e.g.\ $0.7$), the $C$-cycle concentrates enough reward early in the cycle to satisfy $V_{0.7}^{\pi^C}>V_{0.7}^{\pi^A}$ despite its lower steady-state throughput. For large~$\gamma$ (e.g.\ $0.95$), the higher steady-state throughput of the shorter $A$-cycle dominates again.
Therefore the discounted-optimal policy switches $\pi^A\!\to\!\pi^C\!\to\!\pi^A$ as $\gamma$ increases: $\mathrm{TP}(\pi_{0.1})=0.6>0.4=\mathrm{TP}(\pi_{0.7})$, and the map $\gamma\mapsto \mathrm{TP}(\pi_\gamma)$ is not monotone (see Figure \ref{fig:discounted_policy_throughput_counterexample}).
This counterexample confirms that monotonicity of $\gamma\mapsto \mathrm{TP}(\pi_\gamma)$ depends on model structure and cannot be assumed for arbitrary finite MDPs. Which structural conditions guarantee monotonicity remains an open question.

\section{CONCLUSION}
\label{sec:conclusion}
This paper studied discount-factor selection in a reentrant-flow production MDP with steady-state throughput as the objective. Instead of treating the discount factor as a purely algorithmic tuning parameter, we considered it as a production-control choice that balances steady-state performance against computational cost. Our results show that the theoretical link between discounted and average-reward optimization appears empirically in a realistic OR setting, and that selecting the discount factor is nontrivial because values that recover near-steady-state performance can lie well above common defaults.

Three findings stand out. First, throughput showed clear diminishing returns in $\gamma$: most gains were achieved in the early policy transition points, while further increases yielded only small improvements at sharply rising computational cost. Second, across all tested MDP sizes, both the empirical Blackwell discount factors and the discount factors needed for a 1\% throughput gap exceeded 0.99, suggesting that the common default discount factor $\gamma=0.99$ cannot be assumed to recover close steady-state-optimal behavior. Third, warm starts in policy iteration reduce runtime substantially because optimal policies changed only at isolated transition points, making guided search a practical alternative to exhaustive sweeps.

The main limitation is scope. The monotone throughput pattern observed across the tested instances is an empirical regularity of the present production model, not a general property of finite MDPs. A counterexample illustrates this. The proposed search procedure therefore remains a heuristic whose validity must be reassessed when transferred to other problem classes. A second limitation is numerical resolution: the identified search result depends on the chosen discount-factor grid and stopping rule, so finer grids or alternative refinement procedures may shift the reported thresholds.

Future research should proceed in two related directions. First, it should examine more systematically when the monotone throughput pattern holds and where it breaks, both by testing the approach on additional production settings, such as job-shop or flexible flow-shop models, and on standard average-reward benchmark MDPs, and by identifying structural conditions under which $\gamma \mapsto \mathrm{TP}(\pi_\gamma)$ is monotone. This would clarify the applicability of the guided search heuristic and strengthen its theoretical basis.
A natural extension is to apply the methodology to larger-scale multi-product manufacturing networks once the scaling limitations of Blackwell-optimal computation are resolved.
Second, the discount-factor analysis could be complemented by a finite-horizon perspective. Instead of asking only which discount factor approximates steady-state behavior, one could ask which planning horizon yields decisions close to those of the steady-state formulation. This may make the results easier to interpret and provide additional insight into the relationship between discounted, finite-horizon, and steady-state optimization in production-control problems.

\footnotesize

\bibliographystyle{wsc}

\bibliography{demobib}

\section*{AUTHOR BIOGRAPHIES}
\noindent {\bf \MakeUppercase{Tobias Bosse}} is a research engineer in the semiconductor operations team by Robert Bosch GmbH. His research interests include the complex job shop scheduling problem, its influencing factors and reinforcement learning applications. His email address is \email{tobias.bosse@de.bosch.com}.\\

\noindent {\bf \MakeUppercase{Darius Kiabi}} is an M.Sc. student in Industrial Engineering and Management at the Karlsruhe Institute of Technology (KIT) in Karlsruhe, Germany. His research interests focus on optimization methods within logistics and supply chain management, specifically utilizing operations research, artificial intelligence, and simulation. His email address is
\email{darius.kiabi@student.kit.edu}.\\

\noindent {\bf \MakeUppercase{Christophe Senger}} is a Research Associate at the Institute for Material Handling and Logistics (IFL) of the Karlsruhe Institute of Technology (KIT) in Karlsruhe, Germany. His research interests include the application of machine learning to the scheduling of complex production systems, the dimensioning and control of automated storage and retrieval systems, and inventory planning and control. His e-mail address is \email{christophe.senger@kit.edu} and his website is \url{https://www.ifl.kit.edu/mitarbeiter_5625.php}.\\

\noindent {\bf \MakeUppercase{Andrej Gisbrecht}}  is a simulation engineer at the Robert Bosch GmbH. He received his Diploma from the Clausthal University of Technology and his PhD in computer science from the Bielefeld University. He currently works on artificial intelligence and numerical optimization techniques in the area of semiconductor fabrication. His email address is \email{andrej.gisbrecht@de.bosch.com}.

\end{document}